\documentclass[12pt]{article}
\usepackage{amssymb,amsthm,amsmath,latexsym}
\usepackage{url}
\usepackage{color}
\usepackage{comment}
\usepackage{lscape}
\usepackage{mathtools}
\usepackage{enumitem}
\usepackage{graphicx}
\usepackage{array}
\newtheorem{thm}{Theorem}

\newtheorem{lem}[thm]{Lemma}
\newtheorem{cor}[thm]{Corollary}
\theoremstyle{remark}
\newtheorem{rem}[thm]{Remark}
\newcommand{\FF}{\mathbb{F}}
\newcommand{\ZZ}{\mathbb{Z}}
\newcommand{\RR}{\mathbb{R}}
\newcommand{\0}{\mathbf{0}}

\DeclareMathOperator{\Aut}{Aut}

\allowdisplaybreaks

\begin{document}

\title{Extremal Type~II $\mathbb{Z}_{2k}$-codes of length $72$}

\author{
Masaaki Harada\thanks{
Research Center for Pure and Applied Mathematics,
Graduate School of Information Sciences,
Tohoku University, Sendai 980--8579, Japan.
email: \protect\url{mharada@tohoku.ac.jp}
}
}

\maketitle

\begin{abstract}
It is shown that the extremal even unimodular lattice in dimension $72$ found by 
Nebe contains a $2k$-frame for every integer $k\geq 4$. 
As a consequence, there exists an extremal Type II $\mathbb{Z}_{2k}$-code of 
length $72$ for every such $k$.
\end{abstract}

%%%%%%%%%%%%%%%%%%%%%%%%%%%%%%
\section{Introduction}\label{Sec:1}

Mallows, Odlyzko and Sloane~\cite{MOS} showed that the minimum
norm $\min(L)$ of an even unimodular lattice $L$ in dimension $n$ satisfies
\begin{equation}\label{eq:min-bound}
 \min(L)\leq 2\left\lfloor\frac{n}{24}\right\rfloor+2.
\end{equation}
An even unimodular lattice meeting the bound~\eqref{eq:min-bound}
with equality is called \emph{extremal}.
The existence of an extremal even unimodular lattice
in dimension $72$ remained an open question for many
years until Nebe~\cite{N72} constructed such a lattice.
We denote this lattice by $\Gamma_{72}$.

In this paper, we determine all positive integers $k$
for which $\Gamma_{72}$ contains a $2k$-frame.
Since $\min(\Gamma_{72})=8$, a necessary condition for
$\Gamma_{72}$ to contain a $2k$-frame is that $k\geq 4$.
We show that this condition is also sufficient.

For a positive integer $k$, let $\ZZ_{2k}$ denote the ring
of integers modulo $2k$.
A self-dual $\ZZ_{2k}$-code is called Type~II if the
Euclidean weight of every codeword is divisible by
$4k$~\cite{BDHO}.
It follows from~\cite[(1.1)]{HM} that the minimum Euclidean weight
$d_E(C)$ of a Type~II $\ZZ_{2k}$-code $C$ of length
$n\leq 136$ satisfies
\begin{equation}\label{Eq:B}
 d_E(C)\leq 4k\left\lfloor\frac{n}{24}\right\rfloor+4k.
\end{equation}
A Type~II $\ZZ_{2k}$-code meeting the bound~\eqref{Eq:B}
with equality is called \emph{extremal}.
For every positive integer $k$ and every integer
$n\in\{8,16,\ldots,64\}$, there exists an extremal
Type~II $\ZZ_{2k}$-code of length $n$ (see~\cite{HM}).
The existence of a binary  extremal Type~II code of length
$72$ is a long-standing open question
(see~\cite[Section~13.4]{RS-Handbook}).

For every even integer $k\geq 4$, the lattice $\Gamma_{72}$
contains a $2k$-frame, and hence there exists an extremal
Type~II $\ZZ_{2k}$-code of length $72$~\cite[Section~8]{HM}.
The construction of these $2k$-frames uses the sublattice
$\sqrt{2}(\Lambda\perp\Lambda\perp\Lambda)$ of $\Gamma_{72}$,
where $\Lambda$ is the Leech lattice.
Since the norm of every vector of this sublattice is
divisible by $4$, this construction does not yield
a $2k$-frame for any odd integer $k$.
It was asked in~\cite[Remark~8.2]{HM} whether there exists
an extremal Type~II $\ZZ_{2k}$-code of length $72$
for $k=2$ and for each odd positive integer $k$.
In this paper, we give an affirmative answer to this
question for every odd integer $k\geq 5$ by constructing
a $2k$-frame of $\Gamma_{72}$.
We state our main result.

\begin{thm}\label{thm}
Let $k$ be an integer with $k\geq 4$.
Then the following statements hold:
\begin{enumerate}
\item
The extremal even unimodular lattice $\Gamma_{72}$
in dimension $72$ contains a $2k$-frame.
\item
There exists an extremal Type~II $\ZZ_{2k}$-code $C$
of length $72$ such that $A_{2k}(C)\cong\Gamma_{72}$.
\end{enumerate}
\end{thm}

In Section~\ref{Sec:Z10}, we construct an extremal Type~II
$\ZZ_{10}$-code $C_{10,72}$ of length $72$.
Using results of Nebe and Parker~\cite{NP}, we show that
$A_{10}(C_{10,72})\cong\Gamma_{72}$
(Theorem~\ref{thm:Z10}).
A key step in the proof is to reduce the problem of
determining the minimum norm of the lattice $A_{10}(C_{10,72})$ 
in dimension $72$ to a calculation over $\FF_2$
involving the vectors of minimum norm in the Leech lattice.
In Section~\ref{Sec:frames}, we construct an $18$-frame of
$A_{10}(C_{10,72})$.
We also use representations of primes as sums of four
squares to construct a $2p$-frame of $A_{10}(C_{10,72})$
for every prime $p\geq 5$.
Then we complete the proof of Theorem~\ref{thm}.

To keep the proofs concise, we use calculations performed
with \textsc{Magma}~\cite{Magma} to verify matrix identities
and to carry out exhaustive searches over finite sets.
We give programs written in \textsc{Magma}~\cite{Magma} so that the reader
can reproduce these calculations using the matrices in
Table~\ref{tab:XY} and the vectors in Table~\ref{tab:Z}.
All the programs together
took only a few seconds to run using
\textsc{Magma}~\texttt{V2.30-1}.

%%%%%%%%%%%%%%%%%%%%%%%%%%%%%%
\section{Preliminaries}\label{Sec:2}

In this section, we recall the definitions, notation and basic results
used throughout this paper.

%%%%%%%%
\subsection{Unimodular lattices}\label{sec:2U}

Let $L\subset\RR^n$ be a lattice in dimension $n$.
Unless otherwise specified, we use the standard inner product
$(x,y)=xy^T$ on $\RR^n$.
The \emph{dual lattice} $L^*$ of $L$ is defined as
\[
 L^*=\{x\in\RR^n\mid (x,y)\in\ZZ\text{ for all }y\in L\}.
\]
A lattice $L$ is \emph{unimodular} if $L=L^*$.
The \emph{norm} of a vector $x$ is $(x,x)$.
A unimodular lattice $L$ is \emph{even} if the norm of
every vector of $L$ is even.
The \emph{minimum norm} $\min(L)$ of $L$ is the smallest
norm among all nonzero vectors of $L$.
A vector of $L$ of norm $\min(L)$ is called a
\emph{minimum vector} of $L$.

Let $v_1,v_2,\ldots,v_n$ be a $\ZZ$-basis of $L$.
The \emph{Gram matrix} of $L$ with respect to this basis is
$\Phi=((v_i,v_j))_{1\leq i,j\leq n}$.
For vectors $x=(x_1,x_2,\ldots,x_n)$ and
$y=(y_1,y_2,\ldots,y_n)$ of $\RR^n$, we have
\[
 \left(\sum_{i=1}^n x_iv_i,\sum_{j=1}^n y_jv_j\right)
 =\sum_{i=1}^n\sum_{j=1}^n x_iy_j(v_i,v_j)
 =x\Phi y^T.
\]
Thus, we may identify $L$ with $\ZZ^n$ equipped with
the inner product
\[
 (x,y)_\Phi=x\Phi y^T.
\]

Two lattices $L$ and $L'$  with the standard
inner product are \emph{isomorphic}, denoted by $L\cong L'$,
if there exists an $n\times n$ orthogonal matrix $A$ such that
\[
 L'=L\cdot A=\{xA\mid x\in L\}.
\]
Equivalently, $L$ and $L'$ are isomorphic if there exists
a bijective $\ZZ$-linear map from $L$ onto $L'$
preserving inner products.
We also use the latter definition for lattices with
inner products given by Gram matrices.
In particular, two lattices with the same Gram matrix
with respect to suitable bases are isomorphic.
An \emph{automorphism} of $L$ is an isomorphism from $L$
onto itself.
The \emph{automorphism group} $\Aut(L)$ of $L$ is the group
of all automorphisms of $L$ under composition.
If we identify $L$ with $\ZZ^n$ equipped with the inner
product $(x,y)_\Phi$, then an $n\times n$ integer matrix $R$
defines an automorphism $x\mapsto xR$ of $L$ if and only if
\[
 R\Phi R^T=\Phi.
\]
Note that this equality implies $(\det R)^2=1$.
We identify such a matrix $R$ with the corresponding
automorphism of $L$.

%%%%%%%%
\subsection{Self-dual $\ZZ_{2k}$-codes, Construction~A and frames}
\label{Subsec:codes}

We use either $\{0,1,\ldots,2k-1\}$ or
$\{0,\pm1,\ldots,\pm(k-1),k\}$ as a complete set of
representatives for $\ZZ_{2k}$.
A $\ZZ_{2k}$-code $C$ of length $n$ is a $\ZZ_{2k}$-submodule
of $\ZZ_{2k}^n$.
%A \emph{generator matrix} of a $\ZZ_{2k}$-code $C$ is a matrix
%whose rows generate $C$ as a $\ZZ_{2k}$-module.
The \emph{Euclidean weight} of a codeword $x=(x_1,x_2,\ldots,x_n)$ of $C$
is $\sum_{i=1}^n x_i^2$, where each $x_i$ is taken in
$\{0,\pm1,\ldots,\pm(k-1),k\}$.
The \emph{minimum Euclidean weight} $d_E(C)$ of $C$ is the smallest Euclidean
weight among all nonzero codewords of $C$.
The \emph{dual code} $C^\perp$ of $C$ is defined as
\[
 C^\perp=\{x\in\ZZ_{2k}^n\mid x\cdot y=0
 \text{ for all }y\in C\},
\]
where $x\cdot y=\sum_{i=1}^n x_iy_i$.
A $\ZZ_{2k}$-code $C$ is \emph{self-dual} if $C=C^\perp$.
A self-dual $\ZZ_{2k}$-code $C$ is \emph{Type~II} if
the Euclidean weight of every codeword of $C$ is divisible
by $4k$~\cite{BDHO}.
%By~\cite[Lemma~2.2]{BDHO}, it suffices to verify this
%condition for the rows of a generator matrix of $C$.
For a Type~II $\ZZ_{2k}$-code $C$ of length $72$, it follows
from~\eqref{Eq:B} that
\[
 d_E(C)\leq 16k.
\]
Hence, $C$ is extremal if $d_E(C)=16k$.

If $C$ is a self-dual $\ZZ_{2k}$-code of length $n$, then
the lattice
\begin{equation}\label{eq:CA}
 A_{2k}(C)=\frac{1}{\sqrt{2k}}
 \{x\in\ZZ^n\mid (x\bmod 2k)\in C\}
\end{equation}
is a unimodular lattice in dimension $n$, where reduction
modulo $2k$ is taken coordinatewise.
Moreover, $A_{2k}(C)$ is even if and only if $C$ is Type~II
(see~\cite{BDHO} and~\cite[Section~2.4]{HM}).
By~\cite[Theorem~3.1]{BDHO}, we have
\begin{equation}\label{eq:min-Ak}
 \min(A_{2k}(C))=\min\left\{2k,\frac{d_E(C)}{2k}\right\}.
\end{equation}

Let $r$ be a positive integer.
A set $\{f_1,f_2,\ldots,f_n\}$ of $n$ vectors of a lattice
$L$ in dimension $n$ is called an \emph{$r$-frame} of $L$ if
$(f_i,f_j)=r\delta_{ij}$ for $1\leq i,j\leq n$,
where $\delta_{ij}$ is the Kronecker delta.
It is known that an even unimodular lattice $L$ in dimension
$n$ contains a $2k$-frame if and only if there exists a
Type~II $\ZZ_{2k}$-code $C$ of length $n$ such that
$A_{2k}(C)\cong L$ (see~\cite[Section~2.4]{HM}).

%%%%%%%%%%%%%%%%%%%%%%%%%%%%%%
\section{An extremal Type~II $\ZZ_{10}$-code $C_{10,72}$}\label{Sec:Z10}

In this section, we construct a Type~II $\ZZ_{10}$-code
$C_{10,72}$ of length $72$.
To show that $C_{10,72}$ is extremal, we prove that
$A_{10}(C_{10,72})\cong\Gamma_{72}$.

%%%%%%%%
\subsection{Construction of $C_{10,72}$}
\label{Subsec:construction}

Let $I_n$ denote the identity matrix of order $n$.
Let $O$ denote the zero matrix of the appropriate size.
Let
\[
 A=I_{12}\otimes
 \left(
 \begin{array}{rr}
  0&1\\
  -2&1
 \end{array}
 \right),
 B=I_{24}-A \text{ and }
 K=\left(
 \begin{array}{rrr}
  -I_{24}&-B&O\\
  -B&2I_{24}&A\\
  -I_{24}&A&-I_{24}
 \end{array}
 \right).
\]
For the $72\times 12$ integer matrices $X$ and $Y$ given in
Table~\ref{tab:XY}, let $E$ be the $72\times 72$ integer matrix
defined by
\[
 E=\left(
 \begin{array}{cccccc}
  X&KX&K^2X&Y&KY&K^2Y
 \end{array}
 \right).
\]
Let $C_{10,72}$ be the $\ZZ_{10}$-code generated by
the rows of $E$ reduced modulo $10$.

Using \textsc{Magma}~\cite{Magma}, we verified that
$C_{10,72}$ is self-dual, that the Euclidean weight of
each row of $E$ reduced modulo $10$ is divisible by $20$
and that $10E^{-1}$ is an integer matrix.
In the following calculations, \texttt{X} and \texttt{Y} are
the matrices $X$ and $Y$ given in Table~\ref{tab:XY},
respectively.

\begin{small}
\begin{verbatim}
    Z := Integers();
    I := IdentityMatrix(Z,24);
    O := ZeroMatrix(Z,24,24);
    A0 := Matrix(Z,2,2,[0,1,-2,1]);
    A := TensorProduct(IdentityMatrix(Z,12),A0);
    B := I-A;
    K := BlockMatrix(3,3,[-I,-B,O,-B,2*I,A,-I,A,-I]);
    E := BlockMatrix(1,6,[X,K*X,K^2*X,Y,K*Y,K^2*Y]);
    C := LinearCode(ChangeRing(E,Integers(10)));
    assert C eq Dual(C);
    wt := func< t | Min(t mod 10,(-t) mod 10)^2 >;
    assert &and[(&+[wt(t) : t in Eltseq(E[i])]) mod 20 eq 0
                : i in [1..72]];
    assert Denominator(10*ChangeRing(E,Rationals())^-1) eq 1;
\end{verbatim}
\end{small}
From the first two assertions and~\cite[Lemma~2.2]{BDHO},
we see that $C_{10,72}$ is Type~II.

The last assertion shows that $E$ is nonsingular and
that $10E^{-1}$ is an integer matrix.
Since $(10E^{-1})E=10I_{72}$, each row of $10I_{72}$
is an integer linear combination of the rows of $E$.
Hence, we have $10\ZZ^{72}\subseteq\ZZ^{72}E$.
From~\eqref{eq:CA} and the definition of $C_{10,72}$, we have
\[
 A_{10}(C_{10,72})=\frac{1}{\sqrt{10}}
 (\ZZ^{72}E+10\ZZ^{72})
 =\frac{1}{\sqrt{10}}\ZZ^{72}E.
\]
Since $E$ is nonsingular, the rows of $E/\sqrt{10}$
form a $\ZZ$-basis of $A_{10}(C_{10,72})$.
Since we use the standard inner product, the Gram matrix
of $A_{10}(C_{10,72})$ with respect to this basis is given by
\begin{equation}\label{eq:GramE}
 \Psi=\left(\frac{E}{\sqrt{10}}\right)
 \left(\frac{E}{\sqrt{10}}\right)^T
 =\frac{1}{10}EE^T.
\end{equation}

%%%%%%%%%%%%%%%%%%
\begin{table}[p]
\caption{Matrices $X$ and $Y$}
\label{tab:XY}
\centering
\medskip
{\fontsize{7}{6.85}\selectfont
\setlength{\tabcolsep}{3.05pt}
\begin{tabular}{@{}*{12}{>{$}r<{$}}|*{12}{>{$}r<{$}}@{}}
\noalign{\hrule height1pt}
\multicolumn{12}{c|}{\rule{0pt}{7pt}$X$} & \multicolumn{12}{c}{$Y$} \\[1pt] \hline\noalign{\vskip 1.4pt}
0&3&-3&-2&1&0&-1&-1&-2&-1&2&0&-1&-2&1&-1&-2&0&1&2&0&-1&1&-2\\
0&5&-1&-2&-1&0&1&1&-2&-3&-2&0&-3&-2&-1&-3&2&-4&-1&-2&0&1&3&-2\\
-2&1&-2&-4&-1&-2&0&0&1&-1&1&1&0&-3&1&0&1&0&1&0&2&-1&2&-1\\
-2&3&-2&0&-3&-2&0&0&3&-3&-1&-1&0&-1&-1&-4&3&0&3&-4&-2&1&2&1\\
1&-2&0&-2&-2&-2&0&0&-1&-1&0&1&1&0&-1&4&2&1&0&2&2&0&-1&-2\\
1&0&-2&-4&0&-4&-2&-2&3&-1&2&-3&1&-2&3&2&4&1&2&0&0&2&-1&0\\[1pt]
1&-3&-1&0&0&-3&1&1&2&0&1&0&0&2&0&2&2&3&-1&1&-1&-1&-2&0\\
1&1&-1&-2&2&-3&1&-3&0&2&5&-2&-2&0&2&0&0&3&3&1&-1&-1&-4&2\\
-1&3&0&2&2&1&-1&-3&1&2&0&0&-1&0&2&-1&-1&-1&-1&0&-1&0&0&2\\
-3&1&0&2&2&3&1&-1&-1&2&0&4&1&0&-2&-3&-3&-3&-3&0&1&0&0&-2\\
-2&3&1&0&0&0&-3&-2&0&1&-1&-1&1&-2&0&-1&-2&-2&0&1&0&1&1&-1\\
-2&1&-1&0&0&0&-1&2&0&-1&-3&1&3&2&0&-3&-2&-2&-4&-1&0&3&3&-3\\[1pt]
0&1&-2&-1&2&-1&-3&-1&-2&0&2&0&1&0&3&1&0&0&-1&3&1&1&2&0\\
-2&1&-4&-1&4&-1&1&-1&0&-2&0&2&-3&-2&3&-3&2&-2&-1&-1&1&1&4&-2\\
-3&0&-2&0&0&-2&-2&0&2&-1&2&1&2&-1&1&0&0&2&-1&1&2&1&2&-2\\
-1&0&-6&0&0&-2&2&0&2&-3&2&-1&-2&1&-1&-4&0&2&1&-1&-2&3&2&-2\\
0&-2&0&0&-2&-2&0&0&-1&-2&1&-1&0&1&-1&0&1&4&0&1&0&2&-1&-2\\
2&0&-2&-2&0&0&2&-2&-1&0&1&-5&-2&1&3&2&1&2&2&1&-2&4&-1&0\\[1pt]
1&-1&-1&0&1&-1&3&0&1&-2&1&-1&-1&1&0&-1&1&3&-1&-2&-2&0&-1&-2\\
3&1&1&0&-1&1&5&0&-1&2&3&-3&-3&-1&0&1&-1&1&1&-2&-2&0&-3&2\\
0&4&-1&0&0&3&0&-1&-1&1&0&0&-2&-2&1&-1&-3&-1&-2&1&0&1&0&-1\\
-2&2&-1&-2&-2&3&2&3&-1&1&-2&2&0&0&-3&-1&1&-5&-4&1&2&1&2&-1\\
-2&1&-1&-4&-1&1&0&-2&-1&1&-1&0&0&-3&0&1&-2&-1&0&2&1&0&1&-2\\
-2&3&-3&-4&-3&-1&0&2&1&-1&-3&0&4&-1&0&-1&2&-3&0&-2&-1&0&3&-2\\[1pt]
0&-2&0&1&0&0&-1&0&1&1&1&-1&1&2&0&1&-1&2&1&0&0&-1&-2&1\\
0&0&-2&-2&0&0&-2&-2&0&0&4&0&0&0&2&0&-2&2&2&2&0&-2&0&0\\
1&-2&0&0&1&1&0&0&-1&1&1&0&0&1&1&1&-2&0&-1&2&1&-1&-2&0\\
-2&-2&0&-4&0&0&0&0&0&0&2&2&0&-2&2&2&0&0&0&2&2&-2&0&0\\
0&1&0&2&0&2&1&0&-2&1&-1&1&-1&1&-1&-1&-2&0&-1&0&1&-1&0&0\\
0&-2&0&0&-2&0&2&0&-2&0&0&2&0&2&-2&2&0&0&-2&2&2&-2&-2&-2\\[1pt]
-1&0&0&1&-1&1&0&1&-1&-1&-3&1&1&0&-1&0&-1&-1&-2&0&1&0&1&-1\\
-1&-3&-1&1&-1&-1&1&3&1&-1&-1&1&1&3&-1&1&1&1&-3&-1&-1&-1&-1&-1\\
1&0&0&-1&-1&-2&0&0&1&-1&0&-1&0&1&1&2&2&1&0&0&-1&1&0&1\\
0&2&0&0&2&-2&-2&-2&2&2&0&-2&0&0&2&0&0&0&0&0&-2&2&0&2\\
1&0&1&0&0&-1&0&-1&1&1&1&-1&-2&0&0&2&1&1&1&1&-1&-1&-1&1\\
0&2&2&-2&0&-2&-2&-2&0&2&0&-2&0&-2&0&0&-2&0&2&2&0&0&0&0\\[1pt]
2&0&1&0&-2&0&0&0&0&1&0&-1&1&2&-2&1&-1&1&0&0&0&0&-2&1\\
1&-1&-1&-1&-1&-1&-3&-1&-1&1&3&-1&3&1&1&1&-1&1&-1&3&1&1&-1&1\\
1&0&2&0&0&0&-1&0&-1&2&-1&0&1&0&0&2&-1&-1&-1&1&1&-1&-2&1\\
-3&-1&1&-1&-1&-1&-3&1&1&1&1&1&3&-1&1&1&-1&1&-1&1&3&-1&-1&-1\\
-1&0&1&1&-1&0&-1&1&-1&1&-1&2&0&-1&-1&-1&-1&0&-1&-1&1&-2&0&0\\
-1&-1&1&1&-3&-1&1&1&-1&-1&1&1&1&1&-1&-1&1&3&-1&-1&1&-1&-1&-3\\[1pt]
-2&-1&0&0&0&-1&-2&0&-1&-1&-1&1&2&0&0&-1&0&0&-1&0&1&-1&1&-1\\
-1&-1&-1&1&1&-1&1&1&1&-3&1&1&1&1&1&-1&1&1&-1&-3&-1&-1&1&-3\\
1&0&0&1&0&-2&-1&-1&1&0&1&-1&0&1&2&1&0&2&2&-1&-1&0&-1&0\\
1&3&-1&-1&1&1&-1&-3&1&1&1&-1&-1&-1&3&-1&-3&1&1&1&-1&1&-1&-1\\
1&-1&1&2&1&0&0&-1&0&1&1&-1&-2&1&1&0&-1&2&0&1&0&0&-2&0\\
-1&-1&1&-3&1&1&1&-3&-1&1&1&-1&-1&-1&1&1&-3&1&1&3&1&-1&-1&-1\\[1pt]
0&-1&-1&0&1&0&-1&-1&0&1&2&0&1&0&1&1&-2&2&1&2&0&-1&-1&0\\
0&3&-3&-2&1&0&-1&-1&-2&-1&2&0&-1&-2&1&-1&-2&0&1&2&0&-1&1&-2\\
0&-1&0&-2&1&0&0&0&-1&1&1&1&0&-1&1&2&-1&0&-1&2&2&-1&0&-1\\
-2&1&-2&-4&-1&-2&0&0&1&-1&1&1&0&-3&1&0&1&0&1&0&2&-1&2&-1\\
0&-1&1&1&-1&1&1&1&-2&0&-1&2&0&1&-2&1&-1&0&-1&1&1&-1&0&-1\\
1&-2&0&-2&-2&-2&0&0&-1&-1&0&1&1&0&-1&4&2&1&0&2&2&0&-1&-2\\[1pt]
0&-2&0&1&-1&0&0&2&1&-1&-2&1&1&1&-1&1&1&0&-2&0&0&0&1&-1\\
1&-3&-1&0&0&-3&1&1&2&0&1&0&0&2&0&2&2&3&-1&1&-1&-1&-2&0\\
1&1&0&0&0&-1&-1&-1&1&0&0&-2&-1&0&2&1&1&1&1&0&-1&0&0&2\\
-1&3&0&2&2&1&-1&-3&1&2&0&0&-1&0&2&-1&-1&-1&-1&0&-1&0&0&2\\
0&1&1&0&0&0&-1&-2&0&1&1&-1&-1&-2&0&1&0&0&2&1&0&-1&-1&1\\
-2&3&1&0&0&0&-3&-2&0&1&-1&-1&1&-2&0&-1&-2&-2&0&1&0&1&1&-1\\[1pt]
1&0&1&0&-1&0&-2&0&-1&1&1&-1&2&1&0&2&-1&1&0&2&0&0&-1&1\\
0&1&-2&-1&2&-1&-3&-1&-2&0&2&0&1&0&3&1&0&0&-1&3&1&1&2&0\\
-1&0&2&0&0&0&-2&0&0&1&0&1&2&-1&1&2&0&0&-1&1&2&-1&0&0\\
-3&0&-2&0&0&-2&-2&0&2&-1&2&1&2&-1&1&0&0&2&-1&1&2&1&2&-2\\
-1&-1&1&1&-1&-1&-1&1&0&-1&0&2&1&0&-2&-1&0&1&-1&0&1&-1&0&-1\\
0&-2&0&0&-2&-2&0&0&-1&-2&1&-1&0&1&-1&0&1&4&0&1&0&2&-1&-2\\[1pt]
-1&-1&-1&0&1&-1&-1&0&1&-2&-1&1&1&1&0&-1&1&1&-1&0&0&0&1&-2\\
1&-1&-1&0&1&-1&3&0&1&-2&1&-1&-1&1&0&-1&1&3&-1&-2&-2&0&-1&-2\\
1&1&0&1&1&0&-1&-2&0&0&1&-1&-1&-1&2&0&-2&2&1&0&-1&0&-1&0\\
0&4&-1&0&0&3&0&-1&-1&1&0&0&-2&-2&1&-1&-3&-1&-2&1&0&1&0&-1\\
0&-1&1&0&1&1&0&-2&-1&1&1&0&-2&-1&0&1&-2&1&0&2&1&0&-1&0\\
-2&1&-1&-4&-1&1&0&-2&-1&1&-1&0&0&-3&0&1&-2&-1&0&2&1&0&1&-2\\
\noalign{\hrule height1pt}
\end{tabular}
}
\end{table}
%%%%%%%%%%%%%%%%%%

%%%%%%%%
\subsection{$A_{10}(C_{10,72})$ and the Leech lattice}
\label{Subsec:Leech}

Following the construction of $\Gamma_{72}$ given by
Nebe~\cite[Section~2.1]{N72}, we describe $A_{10}(C_{10,72})$
in terms of three copies of the Leech lattice.

Let $\Phi$ be the $24\times 24$ matrix defined by
\[
 \Psi=\left(
 \begin{array}{ccc}
  2\Phi&*&*\\
  *&*&*\\
  *&*&*
 \end{array}
 \right).
\]
From~\eqref{eq:GramE}, we see that $\Psi$ is a Gram
matrix of $A_{10}(C_{10,72})$ and is therefore positive
definite.
Since $2\Phi$ is a principal submatrix of $\Psi$,
$\Phi$ is also positive definite.
Using \textsc{Magma}~\cite{Magma}, we verified that $\Phi$
is an integer matrix with even diagonal entries and that
$\det\Phi=1$.
Let $\Lambda$ be the lattice with Gram matrix $\Phi$.
We also verified using \textsc{Magma}~\cite{Magma} that
$\min(\Lambda)=4$.

\begin{small}
\begin{verbatim}
    Psi := (E*Transpose(E)) div 10;
    assert 10*Psi eq E*Transpose(E);
    Phi := Submatrix(Psi,1,1,24,24) div 2;
    assert 2*Phi eq Submatrix(Psi,1,1,24,24);
    assert &and[IsEven(Phi[i,i]) : i in [1..24]];
    assert Determinant(Phi) eq 1;
    Lambda := LatticeWithGram(Phi);
    assert Minimum(Lambda : Proof := true) eq 4;
\end{verbatim}
\end{small}
Thus, $\Lambda$ is an even unimodular lattice in dimension
$24$ with minimum norm $4$ and is therefore isomorphic to
the Leech lattice~\cite{Co}.
As described in Section~\ref{sec:2U}, we identify $\Lambda$
with $\ZZ^{24}$ equipped with the inner product
\[
 (x,y)_\Phi=x\Phi y^T.
\]

Let
\[
 \Phi_3=\operatorname{diag}(\Phi,\Phi,\Phi)
 \text{ and }
 T=\left(
 \begin{array}{ccc}
  I_{24}&I_{24}&A\\
  O&B&B\\
  O&O&2I_{24}
 \end{array}
 \right).
\]
Since $\Phi_3$ is a Gram matrix of the orthogonal sum of
three copies of $\Lambda$, we identify
$\Lambda\perp\Lambda\perp\Lambda$ with $\ZZ^{72}$ equipped
with the inner product
\[
 (x,y)_{\Phi_3}=x\Phi_3y^T.
\]

We now show that
\begin{equation}\label{eq:AT}
 A_{10}(C_{10,72})\cong\frac{1}{\sqrt{2}}\ZZ^{72}T,
\end{equation}
where the inner product on the right-hand side is given
by $(\ ,\ )_{\Phi_3}$.
Using \textsc{Magma}~\cite{Magma}, we verified that
\begin{align}
 &A+B=I_{24}, AB=BA=2I_{24},\label{eq:AB}\\*
 &A\Phi A^T=B\Phi B^T=2\Phi \text{ and }\label{eq:AA}\\*
 &\frac{1}{2}T\Phi_3T^T=\Psi.\label{eq:T}
\end{align}

\begin{small}
\begin{verbatim}
    Phi3 := DiagonalJoin([Phi,Phi,Phi]);
    T := BlockMatrix(3,3,[I,I,A,O,B,B,O,O,2*I]);
    assert A+B eq I and A*B eq 2*I and B*A eq 2*I;
    assert A*Phi*Transpose(A) eq 2*Phi;
    assert B*Phi*Transpose(B) eq 2*Phi;
    assert T*Phi3*Transpose(T) eq 2*Psi;
\end{verbatim}
\end{small}
Since $\Psi$ is nonsingular, so is $T$.
From~\eqref{eq:T}, we see that the Gram matrix of the rows of
$T/\sqrt{2}$ with respect to $(\ ,\ )_{\Phi_3}$ is $\Psi$.
From~\eqref{eq:GramE}, we see that the rows of $E/\sqrt{10}$
have the same Gram matrix with respect to the standard inner
product. 
Therefore, we have~\eqref{eq:AT}.

%%%%%%%%
\subsection{Identification of $A_{10}(C_{10,72})$ with $\Gamma_{72}$}
\label{Subsec:Nebe}

To show that $A_{10}(C_{10,72})$ is isomorphic to
$\Gamma_{72}$, we first determine the minimum norm of $A_{10}(C_{10,72})$.
We do this without enumerating short vectors in
dimension $72$.
Using~\cite[Lemma~1.2]{NP}, we reduce the problem to
a calculation over $\FF_2$ involving the minimum vectors
of the Leech lattice $\Lambda$.

\begin{thm}\label{thm:Z10}
The lattice $A_{10}(C_{10,72})$ is isomorphic to the
extremal even unimodular lattice $\Gamma_{72}$ in
dimension $72$.
\end{thm}
\begin{proof}
Every extremal even unimodular lattice obtained from
a polarisation of the Leech lattice by the construction
in~\cite[Definition~1.1]{NP} is isomorphic to
$\Gamma_{72}$~\cite[Theorem~1.4]{NP}.
We show that $A_{10}(C_{10,72})$ is obtained in this way
and has minimum norm $8$.

Recall that $\Lambda$ is $\ZZ^{24}$ equipped with the
inner product $(x,y)_\Phi=x\Phi y^T$ and is isomorphic to
the Leech lattice.
Let
\[
 M=\{xA\mid x\in\Lambda\} \text{ and }
 N=\{xB\mid x\in\Lambda\}.
\]
For a vector $x$ of $\Lambda$, it follows from~\eqref{eq:AB} that
\begin{equation}\label{eq:MN}
 \begin{aligned}
  x\in M &\Longleftrightarrow xB\equiv\0_{24}\pmod{2}\text{ and }\\
  x\in N &\Longleftrightarrow xA\equiv\0_{24}\pmod{2}.
 \end{aligned}
\end{equation}
Indeed, if $x=yA$ for some vector $y$ of $\Lambda$, then $xB=2y$.
Conversely, if $xB\equiv\0_{24}\pmod{2}$, then
$x=(xB/2)A\in M$.
The second equivalence follows by interchanging $A$ and $B$.

Since $x=xA+xB$, we have $M+N=\Lambda$.  From~\eqref{eq:MN},
we have $M\cap N=2\Lambda$.
From~\eqref{eq:AA}, we have
\[
 (xA,xA)_\Phi=(xB,xB)_\Phi=2(x,x)_\Phi.
\]
Hence, $M/\sqrt{2}$ and $N/\sqrt{2}$ are both isomorphic to
$\Lambda$.
Since $\Lambda$ is even, the norm of every vector in $M$ or
$N$ is divisible by $4$.
Thus, $M/2\Lambda$ and $N/2\Lambda$ are complementary
totally singular subspaces of $\Lambda/2\Lambda$ with respect
to the quadratic form $x+2\Lambda\mapsto (x,x)_\Phi/2\bmod 2$.
In the terminology of~\cite{NP}, $(M,N)$ is a polarisation
of $\Lambda$.

Following Nebe and Parker~\cite[Definition~1.1]{NP}, let
\[
 \mathcal{L}(M,N)=
 \left\{
 (x_1,x_2,x_3)\in\Lambda\perp\Lambda\perp\Lambda
 \;\middle|\;
 \begin{array}{l}
  x_1+x_2+x_3\in M,\\
  x_1+x_2\in N,\\
  x_1+x_3\in N
 \end{array}
 \right\}.
\]
Let $x_1,x_2,x_3$ be vectors of $\Lambda$ and let
$x=(x_1,x_2,x_3)$.
From~\eqref{eq:MN}, we see that $x\in\mathcal{L}(M,N)$
if and only if
\begin{equation}\label{eq:triples}
 \begin{aligned}
  &x_1A\equiv x_2A\equiv x_3A\pmod{2} \text{ and }\\
  &x_1B+x_2B+x_3B\equiv\0_{24}\pmod{2}.
 \end{aligned}
\end{equation}
Let
\[
 J=\left(
 \begin{array}{ccc}
  A&A&B\\
  A&O&B\\
  O&A&B
 \end{array}
 \right).
\]
Since
\[
 xJ=((x_1+x_2)A,(x_1+x_3)A,(x_1+x_2+x_3)B),
\]
we see that the conditions in~\eqref{eq:triples}
are equivalent to
\[
 xJ\equiv\0_{72}\pmod{2}.
\]

We now show that
\begin{equation}\label{eq:LT}
 \mathcal{L}(M,N)=\ZZ^{72}T
\end{equation}
as sets of triples.
Using \textsc{Magma}~\cite{Magma}, we verified that
$TJ\equiv O\pmod{2}$.

\begin{small}
\begin{verbatim}
    J := BlockMatrix(3,3,[A,A,B,A,O,B,O,A,B]);
    assert IsZero(ChangeRing(T*J,GF(2)));
\end{verbatim}
\end{small}
Thus, every row of $T$ satisfies~\eqref{eq:triples}.
Since these conditions are linear modulo $2$, we have
\[
 \frac{1}{\sqrt{2}}\ZZ^{72}T\subseteq
 \frac{1}{\sqrt{2}}\mathcal{L}(M,N).
\]
We use the inner product $(\ ,\ )_{\Phi_3}$ on both sides.
From~\eqref{eq:AT}, the lattice on the left is unimodular.

As stated immediately after~\cite[Definition~1.1]{NP},
$\mathcal{L}(M,N)$ is even unimodular with quadratic form
given, for a vector $x=(x_1,x_2,x_3)$ of $\mathcal{L}(M,N)$, by
\begin{equation}\label{eq:NPform}
 \frac{1}{4}\sum_{i=1}^3(x_i,x_i)_\Phi
 =\frac{1}{2}\left(\frac{x}{\sqrt{2}},
 \frac{x}{\sqrt{2}}\right)_{\Phi_3}.
\end{equation}
In~\cite{NP}, the value of the quadratic form is one half
of the norm in our notation.
From~\eqref{eq:NPform}, the map $x\mapsto x/\sqrt{2}$
preserves norms and hence, by the polarisation identity,
inner products.
Thus, the lattice on the right is also unimodular.
Taking duals gives the reverse inclusion, since both
lattices are equal to their duals.
This gives~\eqref{eq:LT}.
From~\eqref{eq:AT} and~\eqref{eq:LT}, we have
\begin{equation}\label{eq:AL}
 A_{10}(C_{10,72})\cong\mathcal{L}(M,N).
\end{equation}
Since $\Lambda$, $M/\sqrt{2}$ and $N/\sqrt{2}$ all have
minimum norm $4$, it follows from~\eqref{eq:AL}
and~\cite[Lemma~1.2]{NP} with $d=2$ that
\begin{equation}\label{eq:min68}
 6\leq\min(A_{10}(C_{10,72}))\leq 8.
\end{equation}
Moreover, a vector of norm $6$ exists if and only if there
are three minimum vectors $x_1,x_2,x_3$ of $\Lambda$
satisfying~\eqref{eq:triples}.

We express the criterion in the proof of~\cite[Lemma~3.1]{NP}
in terms of $A$ and $B$.
For each vector $a$ of $\FF_2^{24}$, let
\[
 S_a=\{xB\bmod 2\mid x\in\Lambda, (x,x)_\Phi=4, xA\bmod 2=a\}.
\]
Suppose that $x_1,x_2,x_3$ are minimum vectors of $\Lambda$
with $x_iA\bmod 2=a$ $(i=1,2,3)$.
From~\eqref{eq:triples}, we see that the remaining condition is
\[
 x_3B\equiv x_1B+x_2B\pmod{2}.
\]
Thus, by the definition of $S_a$, we have
\begin{equation}\label{eq:norm6}
\begin{aligned}
 &A_{10}(C_{10,72})\text{ contains a vector of norm }6\\
 &\quad\Longleftrightarrow
 b,c,b+c\in S_a \text{ for some vectors } a,b,c\in\FF_2^{24}.
\end{aligned}
\end{equation}

We now show that the condition on the right-hand side
of~\eqref{eq:norm6} does not hold.
Using \textsc{Magma}~\cite{Magma}, we verified that
\[
 b+c\notin S_a \text{ for all vectors } b,c\in S_a
\]
for every vector $a$ of $\FF_2^{24}$.
The rows of \texttt{ShortestVectorsMatrix(Lambda)} give one
vector from each pair $\{x,-x\}$ of minimum vectors.
Since $x$ and $-x$ are equal modulo $2$, one vector from
each pair suffices to determine all the sets $S_a$.
Here \texttt{Keys(S)} consists of the vectors $a$ for which
$S_a$ is nonempty.

\begin{small}
\begin{verbatim}
    assert BasisMatrix(Lambda) eq I;
    V := ShortestVectorsMatrix(Lambda : Proof := true);
    V := ChangeRing(V,GF(2));
    VA := V*ChangeRing(A,GF(2));
    VB := V*ChangeRing(B,GF(2));
    S := AssociativeArray();
    for i in [1..Nrows(V)] do
        a := VA[i];
        if not IsDefined(S,a) then
            S[a] := {VB[i]};
        else
            Include(~S[a],VB[i]);
        end if;
    end for;
    for a in Keys(S) do
        U := S[a];
        assert &and[b+c notin U : b,c in U];
    end for;
\end{verbatim}
\end{small}
Thus, there are no vectors $a,b,c$ of $\FF_2^{24}$ such that
$b,c,b+c\in S_a$.
From~\eqref{eq:norm6}, we conclude that
$A_{10}(C_{10,72})$ contains no vector of norm $6$.
Since $A_{10}(C_{10,72})$ is even, it follows
from~\eqref{eq:min68} that
\[
 \min(A_{10}(C_{10,72}))=8.
\]
From~\eqref{eq:AT}, \eqref{eq:LT} and~\eqref{eq:NPform}, we see that
the minimum of the quadratic form on $\mathcal{L}(M,N)$
in the notation of~\cite{NP} is
\[
 \frac{1}{2}\min\left(\frac{1}{\sqrt{2}}\ZZ^{72}T\right)
 =\frac{1}{2}\min(A_{10}(C_{10,72}))
 =\frac{8}{2}=4.
\]
From~\eqref{eq:AL} and~\cite[Theorem~1.4]{NP}, we have
\[
 A_{10}(C_{10,72})\cong\Gamma_{72}.
\]
This completes the proof.
\end{proof}

\begin{cor}\label{cor:Z10}
The code $C_{10,72}$ is an extremal Type~II
$\ZZ_{10}$-code of length $72$.
\end{cor}
\begin{proof}
From~\eqref{eq:min-Ak} and Theorem~\ref{thm:Z10}, we have
\[
 8=\min(\Gamma_{72})=\min(A_{10}(C_{10,72}))
 =\min\left\{10,\frac{d_E(C_{10,72})}{10}\right\}.
\]
Hence, we have $d_E(C_{10,72})=80$.
Since $C_{10,72}$ is Type~II, it follows from~\eqref{Eq:B}
that $C_{10,72}$ is extremal.
\end{proof}

%%%%%%%%%%%%%%%%%%%%%%%%%%%%%%
\section{Extremal Type~II $\ZZ_{2k}$-codes of length 72}
\label{Sec:frames}

In this section, we give a proof of  Theorem~\ref{thm}.
The lattice $\Gamma_{72}$ contains a $2k$-frame for every
even integer $k\geq 4$~\cite[Section~8]{HM}.
By Theorem~\ref{thm:Z10}, we have
$A_{10}(C_{10,72})\cong\Gamma_{72}$.
Thus, to prove the first assertion of Theorem~\ref{thm},
it suffices to show that $A_{10}(C_{10,72})$ contains
a $2k$-frame for every odd integer $k\geq 5$.
The second assertion follows from the first by
Lemma~\ref{lem:frame} below.
 
%%%%%%%%
\subsection{Frames in $A_{10}(C_{10,72})$}
\label{Subsec:frames}

Since we need the result for a fixed lattice, we give
a short proof of the following version of~\cite[Lemma~2.1]{HM}.

\begin{lem}\label{lem:frame}
Let $k$ be an integer with $k\geq 4$.
Let $\Gamma$ be an extremal even unimodular lattice
in dimension $72$.
Then $\Gamma$ contains a $2k$-frame if and only if there exists
an extremal Type~II $\ZZ_{2k}$-code $C$ of length $72$ with
$A_{2k}(C)\cong\Gamma$.
\end{lem}
\begin{proof}
By~\cite[Section~2.4]{HM}, it suffices to show that
every Type~II $\ZZ_{2k}$-code $C$ of length $72$ with
$A_{2k}(C)\cong\Gamma$ is extremal.
From~\eqref{Eq:B} and~\eqref{eq:min-Ak}, we have
\[
 8=\min(\Gamma)
 =\min\left\{2k,\frac{d_E(C)}{2k}\right\}
 \leq\frac{d_E(C)}{2k}\leq 8.
\]
Thus, we have $d_E(C)=16k$.
Hence, $C$ is extremal.
\end{proof}

We also use the following lemma by Chapman \cite{Chapman}.

\begin{lem}[{\cite[Lemma~5.1]{Chapman}}]\label{lem:multiple}
Let $L$ be a lattice in dimension $n\equiv 0\pmod{4}$.
If $L$ contains an $r$-frame, then $L$ contains an $rs$-frame
for every positive integer $s$.
\end{lem}

In the proof of Theorem~\ref{thm}, we need to show that
$A_{10}(C_{10,72})$ contains a $2k$-frame for $k=3^j$,
where $j$ is an integer with $j\geq 2$.
Since $2k=18\cdot 3^{j-2}$, it suffices by
Lemma~\ref{lem:multiple} to prove the following lemma.

\begin{lem}\label{lem:small}
The lattice $A_{10}(C_{10,72})$ contains an $18$-frame.
\end{lem}
\begin{proof}
The Leech lattice $\Lambda$ contains a $6$-frame~\cite[Corollary~5.3]{Chapman}.
Taking the union of three copies of this frame, one in each
summand, we obtain a $6$-frame of
$\Lambda\perp\Lambda\perp\Lambda$.

From~\eqref{eq:AT}, we see that it suffices to construct
an $18$-frame of $\frac{1}{\sqrt{2}}\ZZ^{72}T$ with
inner product $(\ ,\ )_{\Phi_3}$.
Let
\[
 D=I_6\otimes
 \left(
 \begin{array}{rrrr}
  0&1&-2&0\\
  0&-1&-2&2\\
  2&0&-2&1\\
  2&-2&-2&1
 \end{array}
 \right)
 \text{ and }
 P=\left(
 \begin{array}{ccc}
  D&I_{24}&I_{24}\\
  I_{24}&D&I_{24}\\
  I_{24}&I_{24}&D
 \end{array}
 \right).
\]
Using \textsc{Magma}~\cite{Magma}, we verified that
\begin{equation}\label{eq:PT}
 PT^{-1}\in\ZZ^{72\times 72} \text{ and } P\Phi_3P^T=6\Phi_3.
\end{equation}

\begin{small}
\begin{verbatim}
    D0 := Matrix(Z,4,4,[0,1,-2,0, 0,-1,-2,2,
                        2,0,-2,1, 2,-2,-2,1]);
    D := TensorProduct(IdentityMatrix(Z,6),D0);
    P := BlockMatrix(3,3,[D,I,I,I,D,I,I,I,D]);
    Q := Rationals();
    assert Denominator(ChangeRing(P,Q)*ChangeRing(T,Q)^-1)
           eq 1;
    assert P*Phi3*Transpose(P) eq 6*Phi3;
\end{verbatim}
\end{small}
From the first part of~\eqref{eq:PT}, we have
\[
 \frac{xP}{\sqrt{2}}=\frac{1}{\sqrt{2}}(xPT^{-1})T
 \in\frac{1}{\sqrt{2}}\ZZ^{72}T
\]
for every vector $x$ of $\ZZ^{72}$.
From the second part of~\eqref{eq:PT}, we have
\[
 \left(\frac{xP}{\sqrt{2}},\frac{yP}{\sqrt{2}}\right)_{\Phi_3}
 =\frac{1}{2}xP\Phi_3P^Ty^T=3(x,y)_{\Phi_3}
\]
for all vectors $x,y$ of $\ZZ^{72}$.
Hence, the map $x\mapsto xP/\sqrt{2}$ sends the above
$6$-frame to an $18$-frame of $\frac{1}{\sqrt{2}}\ZZ^{72}T$.
Therefore, $A_{10}(C_{10,72})$ contains an $18$-frame.
\end{proof}

%%%%%%%%
\subsection{Representations of primes as sums of four squares}
\label{Subsec:four}

We show that every prime $p\geq 5$ can be represented
as a sum of four squares satisfying certain congruence
conditions modulo $9$.
In the construction of a $2p$-frame in
Section~\ref{Subsec:prime}, we divide a linear combination
of four integer matrices by $9$.
The congruence conditions are used to ensure that the
resulting matrix is an integer matrix.

Let $\ZZ_9$ denote the ring of integers modulo $9$.
Let $\mathcal{R}$ be the set of all vectors
$(r_1,r_2,r_3,r_4)$ of $\ZZ_9^4$ satisfying the following
two conditions:
\begin{enumerate}
\item
The number of nonzero entries of $(r_1^2,r_2^2,r_3^2,r_4^2)$
is $2$ or $4$.
\item
There exist indices $i,j$ with $1\leq i<j\leq 4$ such that
\[
 r_i^2\neq 0, r_j^2\neq 0 \text{ and } r_i^2\neq r_j^2.
\]
\end{enumerate}

The following lemma plays a key role in the proof of
Theorem~\ref{thm}.

\begin{lem}\label{lem:four}
For every prime $p\geq 5$, there exist integers $x,y,z,s$ such that
\[
 p=x^2+y^2+z^2+s^2 \text{ and }
 (x,y,z,s)\bmod 9\in\mathcal{R}\cup\{(0,1,1,3)\}.
\]
\end{lem}

\begin{proof}
We treat the primes $p$ with $5\leq p\leq 64$ directly.
For $p>64$, we choose $s$ according to $p\bmod 36$ so
that Legendre's three-square theorem applies to $p-s^2$
and $(x,y,z,s)\bmod 9\in\mathcal{R}$ for every triple
$(x,y,z)$ of integers satisfying $p-s^2=x^2+y^2+z^2$.

For a vector $v=(v_1,v_2,v_3,v_4)$ of $\{0,1,\ldots,8\}^4$,
let $n(v)=\sum_{i=1}^4v_i^2$.
In the following calculations, \texttt{R} and \texttt{Rplus}
consist of the representatives of $\mathcal{R}$ and
$\mathcal{R}\cup\{(0,1,1,3)\}$, respectively.
We put $(n(v)\bmod 9,v_4)$ in \texttt{Bad} for each vector
$v$ outside \texttt{R}.
We performed the following calculations using
\textsc{Magma}~\cite{Magma}.

\begin{small}
\begin{verbatim}
    X9 := CartesianPower({0..8},4);
    SumSq := func< v | &+[v[i]^2 : i in [1..4]] >;
    Sq := func< v | [v[i]^2 mod 9 : i in [1..4] |
                      v[i]^2 mod 9 ne 0] >;
    R := {v : v in X9 | #Sq(v) in {2,4} and
                         #Seqset(Sq(v)) ge 2};
    assert #R eq 2544;
    Rplus := R join {<0,1,1,3>};
    assert Seqset(PrimesInInterval(5,64)) subset
           {SumSq(v) : v in Rplus};
    Bad := {<SumSq(v) mod 9,v[4]> : v in X9 | v notin R};
    for a in [1..36] do
        if GCD(a,36) eq 1 then
            assert exists{s : s in [1..8] |
                (a-s^2) mod 4 in {1,2} and
                <a mod 9,s> notin Bad};
        end if;
    end for;
\end{verbatim}
\end{small}
The first two assertions show that $|\mathcal{R}|=2544$
and that the lemma holds for $5\leq p\leq 64$.

Suppose that $p>64$ and let $a$ be the representative of
$p$ modulo $36$ in $\{1,2,\ldots,36\}$.
Since $\gcd(a,36)=1$, the last assertion gives an integer
$s\in\{1,2,\ldots,8\}$ such that
\begin{equation}\label{eq:choose}
 p-s^2\equiv 1,2\pmod{4} \text{ and }
 (p\bmod 9,s)\notin\texttt{Bad}.
\end{equation}
Here we use $p\equiv a\pmod{4}$ and $p\equiv a\pmod{9}$.
Since $p>64\geq s^2$, we have $p-s^2>0$.
From~\eqref{eq:choose}, we see that $p-s^2$ is not of the
form $4^u(8w+7)$ for nonnegative integers $u,w$, since
such an integer is congruent to $0$ or $3$ modulo $4$.
By Legendre's three-square theorem
(see~\cite[Theorem~14.3.8]{Voight}), there exist integers
$x,y,z$ such that
\[
 p-s^2=x^2+y^2+z^2.
\]
Let $v$ be the representative of $(x,y,z,s)$ modulo $9$
in $\{0,1,\ldots,8\}^4$.
Then $n(v)\equiv p\pmod{9}$ and $v_4=s$.
If $v$ is outside \texttt{R}, then $(p\bmod 9,s)$
belongs to \texttt{Bad}, contrary to~\eqref{eq:choose}.
Hence, we conclude that $(x,y,z,s)\bmod 9\in\mathcal{R}$.
\end{proof}

%%%%%%%%
\subsection{Proof of Theorem~\ref{thm}}
\label{Subsec:prime}

We first construct four sets, each consisting of four
$36\times 36$ integer matrices.
For each prime $p\geq 5$, we choose one of these sets
and use a linear combination of its four matrices to
construct a $2p$-frame of $A_{10}(C_{10,72})$.
The coefficients of the linear combination are obtained
from a representation of $p$ as a sum of four squares
as in Lemma~\ref{lem:four}.

For $n\times n$ matrices $X_1,X_2,X_3$, let
\[
 \operatorname{circ}(X_1,X_2,X_3)=
 \left(
 \begin{array}{ccc}
  X_1&X_2&X_3\\
  X_3&X_1&X_2\\
  X_2&X_3&X_1
 \end{array}
 \right).
\]
For a vector $r=(a,b,c,d)$ of $\ZZ^4$, let
\[
 H(r)=\left(
 \begin{array}{rrrr}
  a&b&c&d\\
  -b&a&-d&c\\
  -c&d&a&-b\\
  -d&-c&b&a
 \end{array}
 \right)
 \text{ and }
 P=\left(
 \begin{array}{cccc}
  1&0&0&0\\
  0&0&0&1\\
  0&1&0&0\\
  0&0&1&0
 \end{array}
 \right).
\]
For a vector $s=(r_1,r_2,r_3)$ of $\ZZ^{12}$, where
$r_1,r_2,r_3$ are vectors of $\ZZ^4$, let
\[
 H_{12}(s)=\operatorname{circ}(H(r_1),PH(r_2),P^2H(r_3)).
\]
For a vector $v=(s_1,s_2,s_3)$ of $\ZZ^{36}$, where
$s_1,s_2,s_3$ are vectors of $\ZZ^{12}$, let
\begin{equation}\label{eq:W}
 W(v)=\operatorname{circ}(H_{12}(s_1),H_{12}(s_2),H_{12}(s_3)).
\end{equation}
Then $W(v)$ is a $36\times 36$ integer matrix.

%%%%%%%%%%%%%%%%%%
\begin{table}[p]
\caption{Column vectors $r_{m,i}^T$}
\label{tab:Z}
\centering
\medskip
{\small
\setlength{\tabcolsep}{3.0pt}
\renewcommand{\arraystretch}{0.94}
\begin{tabular}{@{}*{4}{>{$}r<{$}}@{\hspace{14pt}}*{4}{>{$}r<{$}}%
@{\hspace{14pt}}*{4}{>{$}r<{$}}@{\hspace{14pt}}*{4}{>{$}r<{$}}@{}}
\noalign{\hrule height1pt}
\noalign{\vskip 3pt}
r_{1,1}^T&r_{1,2}^T&r_{1,3}^T&r_{1,4}^T&
r_{2,1}^T&r_{2,2}^T&r_{2,3}^T&r_{2,4}^T&
r_{3,1}^T&r_{3,2}^T&r_{3,3}^T&r_{3,4}^T&
r_{4,1}^T&r_{4,2}^T&r_{4,3}^T&r_{4,4}^T \\ \hline\noalign{\vskip 1.4pt}
0&9&-18&0&2&1&2&-3&-1&4&-2&5&0&1&-2&-3\\
-2&10&5&-2&0&0&0&0&3&-2&-3&2&0&-4&-4&6\\
7&0&0&-6&0&0&1&1&0&4&3&-7&-3&0&3&0\\
4&0&0&9&-6&-3&-1&2&4&2&2&4&1&5&-1&5\\[3pt]
3&-2&-1&-2&2&1&2&6&0&5&-3&-2&1&5&2&2\\
7&-2&-1&-2&-2&-1&3&5&6&2&-6&-2&2&2&-1&-5\\
-2&-4&-2&2&-2&-1&-2&6&-1&1&4&2&1&2&5&-4\\
-2&4&2&-2&-2&-1&-7&-5&5&-2&1&2&-2&3&0&-1\\[3pt]
-3&2&1&2&-4&7&5&-3&1&-3&-4&0&-1&3&-3&-5\\
-2&4&2&-2&5&-2&3&1&-3&0&3&0&4&-1&-4&-1\\
7&-2&-1&-2&5&-2&1&-1&-2&4&-4&-4&-4&-5&1&-2\\
-2&-4&-2&2&-4&7&-1&3&0&3&-3&0&1&1&4&2\\
0&0&0&0&2&1&2&-3&8&4&4&-1&0&1&1&-6\\
4&-2&-1&-5&0&0&0&0&3&4&0&2&0&-4&2&0\\
-5&-6&-3&0&0&0&1&1&0&-8&-3&2&-3&-3&-3&3\\
-5&0&0&-9&-6&-3&-1&2&-2&-7&2&-8&1&-4&-4&-1\\[3pt]
-3&-2&-1&1&5&-2&-1&3&6&-1&6&-2&1&-1&2&-4\\
1&-2&-1&1&4&-7&-3&-1&0&-4&-3&-2&2&5&-1&-2\\
-2&2&1&2&-5&2&-5&3&-1&1&1&-4&1&-4&-4&-1\\
-2&-2&-1&-2&4&-7&-1&1&5&-2&-2&-4&-2&0&3&-7\\[3pt]
3&2&1&-1&2&1&2&-6&-5&3&-1&6&-1&3&-3&-5\\
-2&-2&-1&-2&2&1&-3&-5&6&0&3&0&4&-1&-4&-1\\
1&-2&-1&1&2&1&7&5&1&-2&2&2&-4&-5&1&-2\\
-2&2&1&2&2&1&2&6&0&3&6&0&1&1&4&2\\
0&0&0&0&-7&-8&8&0&-1&4&-2&5&0&1&1&3\\
4&-2&-1&-5&0&-9&0&0&3&-2&-3&2&0&5&2&0\\
-5&-6&-3&0&0&0&1&4&0&4&3&-7&0&-6&3&0\\
-5&0&0&-9&0&0&8&-7&4&2&2&4&4&2&2&5\\[3pt]
-3&-2&-1&1&-4&-2&2&-3&-3&5&0&-2&-2&-1&-4&-4\\
1&-2&-1&1&4&2&3&2&0&2&0&-2&2&2&-1&4\\
-2&2&1&2&-2&-1&4&0&2&1&1&2&-2&5&-1&-1\\
-2&-2&-1&-2&-2&-1&-1&1&-1&-2&7&2&-2&-6&0&-1\\[3pt]
3&2&1&-1&2&1&-4&0&-5&-3&2&0&2&-3&6&4\\
-2&-2&-1&-2&-4&-2&-3&-2&0&0&0&0&4&-4&2&-1\\
1&-2&-1&1&2&1&1&-1&1&4&-7&-4&14&-2&-5&-2\\
-2&2&1&2&-4&-2&2&-3&-6&3&3&0&7&-2&10&-4\\
\noalign{\hrule height1pt}
\end{tabular}
}
\end{table}
%%%%%%%%%%%%%%%%%%

For $m=1,2,3,4$, let $r_{m,1},r_{m,2},r_{m,3},r_{m,4}$
be the four vectors of length $36$ whose transposes are
given in columns $4m-3,4m-2,4m-1$ and $4m$ of
Table~\ref{tab:Z}, respectively.
With $W$ as given in~\eqref{eq:W}, let 
\[
W_{m,i}=W(r_{m,i})
\]
for $i=1,2,3,4$.

In the following calculations, \texttt{data} is the
$36\times 16$ integer matrix given in Table~\ref{tab:Z}
and \texttt{P4} is the $4\times 4$ matrix $P$ defined above.
We construct the matrices $W_{m,i}$ as follows, where
\texttt{W[m][i]} is $W_{m,i}$.

\begin{small}
\begin{verbatim}
    P4 := Matrix(Z,4,4,[1,0,0,0, 0,0,0,1,
                        0,1,0,0, 0,0,1,0]);
    function circ(X1,X2,X3)
        return BlockMatrix(3,3,[X1,X2,X3,X3,X1,X2,
                                X2,X3,X1]);
    end function;
    function H(r)
        a,b,c,d := Explode(r);
        return Matrix(Z,4,4,[a,b,c,d, -b,a,-d,c,
                             -c,d,a,-b, -d,-c,b,a]);
    end function;
    function H12(s)
        return circ(H(s[1..4]),P4*H(s[5..8]),
                    P4^2*H(s[9..12]));
    end function;
    function W36(v)
        return circ(H12(v[1..12]),H12(v[13..24]),
                    H12(v[25..36]));
    end function;
    r := [Eltseq(v) : v in Rows(Transpose(data))];
    W := [[W36(r[4*(m-1)+i]) : i in [1..4]]
                               : m in [1..4]];
\end{verbatim}
\end{small}
For indeterminates $a,b,c,d$, let
\begin{equation}\label{eq:Wm}
 W_m(a,b,c,d)=aW_{m,1}+bW_{m,2}+cW_{m,3}+dW_{m,4}.
\end{equation}
For $m=1,2,3,4$, we verified the following identity
and congruence using \textsc{Magma}~\cite{Magma}.
\begin{align}
 W_m(a,b,c,d)W_m(a,b,c,d)^T
 &=405(a^2+b^2+c^2+d^2)I_{36},\label{eq:WW}\\*
 (I_2\otimes W_m(a,b,c,d))E^T
 &\equiv O\pmod{5}.\label{eq:WUV}
\end{align}
Here the congruence holds coefficientwise.

\begin{small}
\begin{verbatim}
    R4<a,b,c,d> := PolynomialRing(Z,4);
    for m in [1..4] do
        L := &+[R4.i*ChangeRing(W[m][i],R4) : i in [1..4]];
        assert L*Transpose(L) eq
            405*(a^2+b^2+c^2+d^2)*IdentityMatrix(R4,36);
        G := DiagonalJoin(L,L)*ChangeRing(Transpose(E),R4);
        assert IsZero(ChangeRing(G,PolynomialRing(GF(5),4)));
    end for;
\end{verbatim}
\end{small}

Let $S_4$ denote the symmetric group on $\{1,2,3,4\}$.
For a permutation $\pi\in S_4$, let $i^\pi$ denote the image of $i$
under $\pi$.
A vector $(a,b,c,d)$ is called a \emph{signed permutation} of
a vector $(r_1,r_2,r_3,r_4)$ if there exist a permutation
$\pi\in S_4$ and signs $\varepsilon_i\in\{1,-1\}$
$(i=1,2,3,4)$ such that
\[
 (a,b,c,d)=
 (\varepsilon_1r_{1^\pi},\varepsilon_2r_{2^\pi},
 \varepsilon_3r_{3^\pi},\varepsilon_4r_{4^\pi}).
\]
Recall the definition of $\mathcal{R}$ given at the
beginning of Section~\ref{Subsec:four}.

\begin{lem}\label{lem:mod9}
Let $(r_1,r_2,r_3,r_4)$ be a vector of
$\mathcal{R}\cup\{(0,1,1,3)\}$.
Then there exist an index $m\in\{1,2,3,4\}$ and
a signed permutation $(a,b,c,d)$ of $(r_1,r_2,r_3,r_4)$
such that
\begin{equation}\label{eq:mod9}
 aW_{m,1}+bW_{m,2}+cW_{m,3}+dW_{m,4}\equiv O\pmod{9}.
\end{equation}
\end{lem}
\begin{proof}
We verify the assertion directly using \textsc{Magma}~\cite{Magma}.
Here \texttt{X9} and \texttt{Rplus} are as in the proof of
Lemma~\ref{lem:four}.
For each of the $9^4$ vectors in \texttt{X9}, we check
whether~\eqref{eq:mod9} holds for some index $m\in\{1,2,3,4\}$.
We collect all such vectors in \texttt{C9}.

\begin{small}
\begin{verbatim}
    W9 := [[ChangeRing(M,Integers(9)) : M in w] : w in W];
    C9 := {v : v in X9 | exists{m : m in [1..4] |
        IsZero(&+[v[i]*W9[m][i] : i in [1..4]])}};
    S := CartesianPower({-1,1},4);
    for r in Rplus do
        assert exists{<pi,e> : pi in Sym(4), e in S |
            <(e[i]*r[i^pi]) mod 9 : i in [1..4]> in C9};
    end for;
\end{verbatim}
\end{small}
The last assertion verifies that each vector of \texttt{Rplus}
has a signed permutation in \texttt{C9}.
\end{proof}

By Lemma~\ref{lem:small}, $A_{10}(C_{10,72})$ contains an $18$-frame.
By Lemma~\ref{lem:four}, for every prime $p\geq 5$,
there exist integers $x,y,z,s$ such that
\[
 p=x^2+y^2+z^2+s^2 \text{ and }
 (x,y,z,s)\bmod 9\in\mathcal{R}\cup\{(0,1,1,3)\}.
\]
By Lemma~\ref{lem:mod9}, there exists a signed permutation
$(a,b,c,d)$ of $(x,y,z,s)\bmod 9$
satisfying~\eqref{eq:mod9} for some index $m\in\{1,2,3,4\}$.
Finally, we give a proof of Theorem~\ref{thm} using these lemmas.

\begin{proof}[Proof of Theorem~\ref{thm}]
Let $k$ be an integer with $k\geq 4$.
If $k$ is even, then $\Gamma_{72}$ contains a $2k$-frame~\cite[Section~8]{HM}.
Thus, to prove the first assertion (i), we may assume that
$k$ is odd.
In this case, we have $k\geq 5$.

By Theorem~\ref{thm:Z10}, we have
$A_{10}(C_{10,72})\cong\Gamma_{72}$.
Hence, it suffices to show that $A_{10}(C_{10,72})$
contains a $2k$-frame.
We consider two cases according to whether $k$ is prime
or composite.

%%%%
\begin{enumerate}[label=\textbf{Case \arabic*.},itemindent=*]
\item
\textbf{$k=p$, where $p$ is a prime.}
Take integers $x,y,z,s$ as given in Lemma~\ref{lem:four}.
By Lemma~\ref{lem:mod9}, we can choose
an index $m\in\{1,2,3,4\}$ and a signed permutation of
$(x,y,z,s)\bmod 9$ such that~\eqref{eq:mod9} holds.
Let $(a,b,c,d)$ be the vector obtained by applying
the same permutation and sign changes to $(x,y,z,s)$.
Since reduction modulo $9$ commutes with permutations
and sign changes, $(a,b,c,d)\bmod 9$ is the signed
permutation chosen above.
From~\eqref{eq:Wm} and~\eqref{eq:mod9}, we have
\[
 W_m(a,b,c,d)
 =aW_{m,1}+bW_{m,2}+cW_{m,3}+dW_{m,4}
 \equiv O\pmod{9}.
\]
Since $(a,b,c,d)$ is a signed permutation of $(x,y,z,s)$,
we have
\begin{equation}\label{eq:sum-p}
 a^2+b^2+c^2+d^2=x^2+y^2+z^2+s^2=p.
\end{equation}
For this choice of $m$, let
\begin{equation}\label{eq:Fm}
 F_m=\frac{2}{9\sqrt{10}}(I_2\otimes W_m(a,b,c,d)).
\end{equation}
From~\eqref{eq:mod9} and~\eqref{eq:Fm}, we see that
$\sqrt{10}F_m$ is an integer matrix.
From~\eqref{eq:WUV} and~\eqref{eq:Fm}, we have
\[
 9\sqrt{10}F_mE^T=2(I_2\otimes W_m(a,b,c,d))E^T\equiv O\pmod{10}.
\]
Since $\gcd(9,10)=1$, we have
\[
 \sqrt{10}F_mE^T\equiv O\pmod{10}.
\]
Since $C_{10,72}$ is generated by the rows of $E$
reduced modulo $10$, it follows that each row of
$\sqrt{10}F_m$, when reduced modulo $10$, belongs to
$C_{10,72}^\perp$, that is, to $C_{10,72}$ by self-duality.
From~\eqref{eq:CA}, we conclude that the rows of $F_m$ belong to
$A_{10}(C_{10,72})$.
From~\eqref{eq:WW}, \eqref{eq:sum-p} and~\eqref{eq:Fm}, we have
\begin{align*}
 F_mF_m^T
 &=\frac{4}{810}
 \left(I_2\otimes
 \left(W_m(a,b,c,d)W_m(a,b,c,d)^T\right)\right)\\*
 &=\frac{4}{810}\cdot 405(a^2+b^2+c^2+d^2)I_{72}\\*
 &=2pI_{72}.
\end{align*}
Therefore, the rows of $F_m$ form a $2p$-frame of $A_{10}(C_{10,72})$.

%%%%
\item
\textbf{$k$ is composite.}
If $k$ has a prime divisor $p\geq 5$, then by Case~1
and Lemma~\ref{lem:multiple}, we obtain a $2k$-frame
of $A_{10}(C_{10,72})$.
Suppose now that $k$ has no prime divisor greater than $3$.
Since $k$ is odd and $k\geq 5$, we have $k=3^j$ for some
integer $j\geq 2$.
Hence, we have $9\mid k$.
By Lemma~\ref{lem:small}, $A_{10}(C_{10,72})$ contains
an $18$-frame.
By Lemma~\ref{lem:multiple}, we again obtain a $2k$-frame
of $A_{10}(C_{10,72})$.
\end{enumerate}
%%%%%%

From Cases~1 and~2, we see that $A_{10}(C_{10,72})$
contains a $2k$-frame for every odd integer $k\geq 5$.
Therefore, by Theorem~\ref{thm:Z10} and
\cite[Section~8]{HM}, $\Gamma_{72}$ contains
a $2k$-frame for every integer $k\geq 4$.
This shows the first assertion (i).

Since $\Gamma_{72}$ is an extremal even unimodular lattice
in dimension $72$, it follows from Lemma~\ref{lem:frame} that
for every integer $k\geq 4$, there exists an extremal Type~II
$\ZZ_{2k}$-code $C$ of length $72$ with
$A_{2k}(C)\cong\Gamma_{72}$.
This shows the second assertion (ii).
\end{proof}

We end this paper with the following remark.

\begin{rem}
We have shown that there exists an extremal Type~II
$\ZZ_{2k}$-code of length $72$ for every integer $k\geq 4$.
The existence of such a code remains open for $k=1,2,3$
(see~\cite[Remark~8.2]{HM}).
Since $\min(\Gamma_{72})=8$, the lattice $\Gamma_{72}$
contains no $2$-frame, $4$-frame or $6$-frame.
Hence, for $k=1,2,3$, such a code cannot be constructed
from a $2k$-frame of $\Gamma_{72}$.
\end{rem}

%%%%%%%%%%%%%%%%%%%%%%%%%%%%%%
\bigskip
\noindent
\textbf{Acknowledgments.}
This work was supported by JSPS KAKENHI Grant Numbers 23K25784 and
25K21995.

%%%%%%%%%%%%%%%%%%%%%%%%%%%%%%
\bigskip
\noindent
\textbf{Declaration of Generative AI Use.}
In December 2026, the author used OpenAI's ChatGPT (GPT-6.3 Astra)
to assist with the English text, the proofs and the \textsc{Magma}~\cite{Magma} calculations.
The author independently verified all mathematical arguments
and computational results.

%%%%%%%%%%%%%%%%%%%  References  %%%%%%%%%%%%%%%%%%%%%%%%

%%%%%%%%%%%%%%%%%%%%%%%%%%


\begin{thebibliography}{99}

\bibitem{BDHO}E. Bannai, S.T. Dougherty, M. Harada and M. Oura,
Type~II codes, even unimodular lattices, and invariant rings,
\textsl{IEEE Trans.\ Inform.\ Theory}
\textbf{45} (1999), 1194--1205.

\bibitem{Magma}W. Bosma, J. Cannon and C. Playoust,
The Magma algebra system I: The user language,
\textsl{J. Symbolic Comput.}
\textbf{24} (1997), 235--265.

\bibitem{Chapman}R. Chapman,
Double circulant constructions of the Leech lattice,
\textsl{J. Austral.\ Math.\ Soc.\ Ser.~A}
\textbf{69} (2000), 287--297.

\bibitem{Co}J.H. Conway,
A characterisation of Leech's lattice,
\textsl{Invent.\ Math.}
\textbf{7} (1969), 137--142.

\bibitem{HM}M. Harada and T. Miezaki,
On the existence of extremal Type~II $\ZZ_{2k}$-codes,
\textsl{Math.\ Comp.}
\textbf{83} (2014), 1427--1446.

%\bibitem{MS73}C.L. Mallows and N.J.A. Sloane,
%An upper bound for self-dual codes,
%\textsl{Inform.\ Control}
%\textbf{22} (1973), 188--200.

\bibitem{MOS}C.L. Mallows, A.M. Odlyzko and N.J.A. Sloane,
Upper bounds for modular forms, lattices, and codes,
\textsl{J. Algebra}
\textbf{36} (1975), 68--76.

\bibitem{N72}G. Nebe,
An even unimodular $72$-dimensional lattice of minimum $8$,
\textsl{J. Reine Angew.\ Math.}
\textbf{673} (2012), 237--247.

\bibitem{NP}G. Nebe and R. Parker,
On extremal even unimodular $72$-dimensional lattices,
\textsl{Math.\ Comp.}
\textbf{83} (2014), 1489--1494.

\bibitem{RS-Handbook}E.M. Rains and N.J.A. Sloane,
Self-dual codes, \textsl{Handbook of Coding Theory},
V.S. Pless and W.C. Huffman (Editors),
Elsevier, Amsterdam, 1998, pp.\ 177--294.

\bibitem{Voight}J. Voight,
\textsl{Quaternion Algebras}, Graduate Texts in Mathematics \textbf{288},
Springer, Cham, 2021.

\end{thebibliography}
\end{document}